\documentclass[11pt]{article}
\usepackage{amsmath,amsthm,amssymb,color,latexsym, tabularx}
\usepackage[utf8]{inputenc}
\usepackage{color}
\usepackage[a4paper,hmargin=0.8in,vmargin=0.65in]{geometry}
\usepackage{mathrsfs}
\usepackage{microtype,titling}
\pretitle{\begin{center}\LARGE}
\posttitle{\par\end{center}\vspace{-0.5em}}
\preauthor{\begin{center}\large\begin{tabular}[t]{c}}
\postauthor{\end{tabular}\par\end{center}\vspace{-0.7em}}
\predate{\begin{center}}
\postdate{\par\end{center}\vspace{-0.6em}}
\usepackage[hidelinks]{hyperref}

\newtheorem{theorem}{Theorem}

\newtheorem{lemma}[theorem]{Lemma}

\title{A short proof of the $3$-Decomposition Conjecture}

\author{Alexandr Kostochka\thanks{University of Illinois at Urbana--Champaign, Urbana, IL 61801.
\href{mailto:kostochk@illinois.edu}{\texttt{kostochk@illinois.edu}}.
The research of the first author is supported in part by NSF RTG Grant DMS-1937241.}
\and Jicheng Ma\thanks{School of Mathematics, Renmin University of China, Beijing, 100872, China.
\href{mailto:mjc191812@ruc.edu.cn}{\texttt{mjc191812@ruc.edu.cn}}.}
\and Hehui Wu\thanks{Shanghai Center for Mathematical Sciences, Fudan University, Shanghai, 200433, China.
\href{mailto:hhwu@fudan.edu.cn}{\texttt{hhwu@fudan.edu.cn}}.}
\and Zimu Xiang\thanks{Shanghai Center for Mathematical Sciences, Fudan University, Shanghai, 200433, China.
\href{mailto:zimuxiang@fudan.edu.cn}{\texttt{zimuxiang@fudan.edu.cn}}.}}

\date{\today}

\begin{document}

\maketitle

\begin{abstract}
We simplify Ma's proof of the $3$-Decomposition Conjecture, which states that every connected cubic loopless multigraph admits an edge partition into a spanning tree, a $2$-regular subgraph, and a matching.
We show that if a connected $\{1,3\}$-graph has at least two leaves and each bridge separates two of them, then it has a matching whose complement consists of a tree containing all the leaves and a collection of cycles.
To prove this, we maximize the order of the tree component containing a fixed leaf and use parity to find an alternating path that enlarges the tree whenever it misses another leaf.
A removable cycle theorem then yields the desired decomposition.
\end{abstract}

\section{Introduction}

The $3$-Decomposition Conjecture, proposed by Hoffmann-Ostenhof~\cite{HO11}, states that every connected cubic loopless multigraph admits an edge partition into a spanning tree, a $2$-regular subgraph, and a matching.
Ozeki and Ye~\cite{OY16} proved it for $3$-connected planar and projective-planar cubic graphs, and Hoffmann-Ostenhof, Kaiser, and Ozeki~\cite{HKO18} subsequently settled the planar case in full.
Fan, Guo, and Zhou~\cite{FGZ26} obtained an approximate decomposition with an explicit upper bound on the number of additional paths of length two.

In August 2026, Ma~\cite{Ma26} proved the $3$-Decomposition Conjecture by studying the complement of a matching of prescribed size in a bridgeless subcubic graph.
We retain Ma's method of enlarging a tree component by switching along an alternating path in the symmetric difference of two matchings, stopping when the path first enters the tree.
To avoid induction on the number of degree-two vertices, we work in a fixed $\{1,3\}$-graph and maximize the order of the tree component containing a prescribed leaf.
If the tree misses another leaf, a parity argument supplies such a path, and the switch contradicts maximality.
Thus the tree contains every leaf, and we use the same removable cycle lemma as Ma to deduce the conjecture.

\section{A tree containing all leaves}\label{sec:matching}

All graphs are finite and loopless, and parallel edges are allowed.
For an edge set $F$, the graph $G-F$ is obtained by deleting the edges in $F$ and retaining all vertices.
For a nonnegative integer $i$ and a multigraph $G$, $V_i(G)$ denotes the set of the vertices of $G$ of degree $i$, and we let $n_i(G)=|V_i(G)|$.
If the graph is clear from the context, we write just $V_i$ and $n_i$.
A multigraph $G$ is a $\{1,3\}$-(multi)graph if $V(G)=V_1\cup V_3$.

The following theorem also follows from Plesn\'{\i}k's theorem~\cite[Theorem~1]{Ple72} by deleting the other two edges at one end of the prescribed edge.

\begin{theorem}[{Sch\"onberger~\cite{Sch35}}]\label{t1}
Let $G$ be a bridgeless cubic multigraph.
For every $e\in E(G)$, there is a perfect matching of $G$ containing $e$.
\end{theorem}

\begin{lemma}\label{lem:tree}
Let $G$ be a connected $\{1,3\}$-graph with $n_1\ge 2$.
Suppose that for every bridge $e$ of $G$, each component of $G-e$ contains a leaf of $G$.
Then $G$ has a matching $M$ such that one component of $G-M$ is a tree containing $V_1$ and every other component is a cycle.
\end{lemma}

\begin{proof}
We first claim that for any partition of $V_1$ into two nonempty sets $A,B$, there is a matching covering $V_3$ and missing an odd number of leaves in each part.
Add two new vertices $a,b$, a cycle on $A\cup\{a\}$, a cycle on $B\cup\{b\}$, and the edge $ab$.
For a part of size one, use two parallel edges for its cycle.
The resulting multigraph is cubic.
For each bridge $e$ of $G$, the added edges connect a leaf on one side of $e$ to a leaf on the other, so deleting $e$ leaves the augmented graph connected.
The new cycle edges lie on their respective cycles, and a path in $G$ from $A$ to $B$ gives a cycle through $ab$, so the augmented graph is bridgeless.
By Theorem~\ref{t1}, there is a perfect matching containing a cycle edge at $a$ and hence avoiding $ab$.
Its restriction to $G$ covers $V_3$.
In each part, one leaf is matched to the new vertex and the other leaves not covered in $G$ are paired on the added cycle, proving the claim.

Fix $x\in V_1$.
Among all matchings $M$ for which the component $Q$ of $G-M$ containing $x$ is a tree and every cubic vertex outside $Q$ is covered, choose one maximizing $|V(Q)|$.
Such matchings exist by the claim with $A=\{x\}$, since the path from $x$ in the complement of the resulting matching must end at another leaf.

Put $X=V(G)\setminus V(Q)$ and suppose that $A=V_1\cap X$ is nonempty.
In $(G-M)[X]$, the vertices of odd degree are precisely the leaves of $A$ not covered by $M$, so their number is even.
By the claim, there is a matching $N$ covering $V_3$ and missing an odd number of leaves of $A$.
Thus an odd number of leaves of $A$ are covered by exactly one of $M,N$.
The vertices of $X$ that have degree one in $M\triangle N$ are precisely these leaves, since both matchings cover every cubic vertex of $X$.
Some path component of $M\triangle N$ therefore has one end $y$ in $X$ and the other in $Q$.

Let $P$ be the segment of this path from $y$ to its first vertex $q$ in $Q$, and let $wq$ be its last edge.
All edges between $Q$ and $X$ belong to $M$, since $Q$ is a component of $G-M$.
Since $y$ is an endpoint of $M\triangle N$ and the last edge $wq$ of $P$ lies in $M$, switching along $P$ gives a matching $M_1=M\triangle E(P)$.
Every internal vertex of $P$ remains covered, and $y$ is a leaf, so $M_1$ covers every cubic vertex of $X$.
In $G-M_1$, the edges with both ends in $V(Q)$ still form $Q$, and $wq$ is the only edge between $Q$ and $X$.
Every vertex of $X$ has degree at most two in $G-M_1$, so $w$ has degree at most one in $(G-M_1)[X]$.
Thus the component of $(G-M_1)[X]$ containing $w$ is a path, possibly a single vertex.
Joining this path to $Q$ by $wq$ gives the tree component of $G-M_1$ containing $x$, contradicting the maximality of $|V(Q)|$.

Thus $Q$ contains $V_1$.
Every vertex outside $Q$ has degree two in $G-M$, so every other component is a cycle.
\end{proof}

\section{Proof of the $3$-Decomposition Conjecture}\label{sec:decomp}

A cycle $C$ in a connected graph $G$ is \emph{separating} if $G-E(C)$ is disconnected.
A connected graph is \emph{fragile} if every cycle in it is separating.
We use the following form of the removable cycle lemma of Borse and Waphare~\cite{BW09}.
The proof in~\cite[Theorem~2.2]{Ma26} also applies to loopless multigraphs, with a pair of parallel edges counted as a cycle of length two.

\begin{lemma}\label{removable}
Let $G$ be a connected multigraph and let $Q$ be a nonempty connected subgraph of $G$.
Suppose that $G-E(Q)$ contains a cycle and that $d_G(v)\ge 3$ for every $v\notin V(Q)$.
Then $G-E(Q)$ contains a cycle $C$ such that $G-E(C)$ is connected.
\end{lemma}

\begin{theorem}[$3$-Decomposition Conjecture]\label{3dc}
Every connected cubic multigraph has an edge partition into a spanning tree, a $2$-regular subgraph, and a matching.
\end{theorem}
\begin{proof}
Let $G$ be a connected cubic multigraph.
Choose a maximal $2$-regular subgraph $C$ such that $H=G-E(C)$ is connected, allowing $C$ to be empty.
Every vertex of $C$ has degree one in $H$, so $H$ is a $\{1,3\}$-graph and every cycle of $H$ is vertex-disjoint from $C$.
If $H-E(D)$ were connected for some cycle $D$ of $H$, then $C\cup D$ would contradict the maximality of $C$.
Thus $H$ is fragile.

If a nonempty connected subgraph $R$ of $H$ contains every leaf of $H$, then $H-E(R)$ is acyclic by Lemma~\ref{removable}, since $H$ is fragile and every vertex outside $R$ is cubic.
It follows that $n_1(H)\ge 2$, since otherwise taking $R$ to be a single vertex with $V_1(H)\subseteq V(R)$ would make $H$ a nontrivial tree with at most one leaf.
Now suppose that for some bridge $e$ of $H$, a component $U$ of $H-e$ contains no leaf of $H$.
The other component contains every leaf of $H$, so taking it as $R$ shows that $U$ is acyclic.
However, the endpoint of $e$ in $U$ has degree two in $U$ and every other vertex has degree three in $U$, so $U$ contains a cycle, a contradiction.

Now we may apply Lemma~\ref{lem:tree} to get a matching $M$ of $H$ such that one component $T$ of $H-M$ is a tree containing every leaf of $H$ and every other component is a cycle.
Taking $R=T$ shows that $H-E(T)$ is acyclic, so there is no such cycle component.
Thus $T=H-M$ spans $H$, consequently $G$, and $E(T)$, $E(C)$, and $M$ form the required partition of $E(G)$.

\end{proof}

\end{document}